\documentclass[12pt]{amsart}
\usepackage{amscd, amsfonts, amssymb}
\usepackage{fullpage}
\usepackage{latexsym}
\usepackage{verbatim}
\usepackage{enumerate}
\usepackage[all,cmtip]{xy}
\usepackage{hyperref}

\newcommand{\iso}{\cong}
\newcommand{\NN}{{\mathbb N}}
\newcommand{\ZZ}{{\mathbb Z}}

\newcommand{\FF}{{\mathbb F}}

\newcommand{\CC}{{\mathbb C}}

\newcommand{\SL}{{\rm SL}}
\newcommand{\PSL}{{\rm PSL}}
\newcommand{\GL}{{\rm GL}}

\numberwithin{equation}{section}

\newtheorem{thm}[equation]{Theorem}

\newtheorem{lem}[equation]{Lemma}
\newtheorem{cor}[equation]{Corollary}
\newtheorem{prop}[equation]{Proposition}

\theoremstyle{definition}
\newtheorem{defn}[equation]{Definition}
\newtheorem{ex}[equation]{Example}

\theoremstyle{remark}
\newtheorem{rem}[equation]{Remark}
\theoremstyle{remark}

\newcommand{\ovl}{\overline}


\date{December 9, 2026}

\title[First-order criteria for solvability of linear groups]
{First-order criteria for solvability of linear groups}

\author[A.\ Borhani]{Amir Borhani}
\address
{Institute of Mathematics,
University of Aberdeen,
King's College,
Fraser Noble Building,
Aberdeen AB24 3UE,
United Kingdom}
\email{B.Martin@abdn.ac.uk}

\author[B.\ Martin]{Benjamin Martin}
\address
{Institute of Mathematics,
University of Aberdeen,
King's College,
Fraser Noble Building,
Aberdeen AB24 3UE,
United Kingdom}
\email{a.borhani.23@abdn.ac.uk}

\begin{document}

\begin{abstract}
 J. Wilson showed that the first-order sentence $\psi_{56}$ given by
 $$ (\forall g)\ g\neq 1 \implies (\forall h_1,\ldots, h_{56})\,(\forall k_1,\ldots, k_{56})\ \prod_{i=1}^{56} [g^{h_i}, g^{k_i}]\neq g $$
 axiomatises solvability for the class of finite groups.  We prove that solvability is axiomatised for the class of linear groups by a single sentence, and we find a parameter-free formula which characterises the elements of the solvable radical of every linear group.  The proof rests on the following result: if $\Gamma$ is a nonsolvable linear group then, after successively factoring out at most three centralisers of conjugacy classes, we obtain a nontrivial group which is finite and nonsolvable, or has no nontrivial abelian normal subgroups.  We prove that $\psi_{56}$ axiomatises solvability for the class of linear algebraic groups over an algebraically closed field, but that no universal sentence axiomatises solvability for the class of linear groups. 
 
 We also prove that solvability is not axiomatised for the class of topologically finitely generated profinite groups by any set of sentences.
\end{abstract}

\maketitle

\section{Introduction}
\label{sec:intro}

In this paper we study some model-theoretic questions concerning linear groups.  Much work has been done in recent years on the model theory of various classes of groups including finite groups \cite{CW}, \cite{felgner}, \cite{wilson94}, \cite{wilson06}, \cite{wilson09}, linear groups \cite{wilson11}, profinite groups \cite{helbig}, \cite{JL}, \cite{NST}, finitely generated groups \cite{nies} and pseudo-finite groups \cite{macpherson}.  Typical questions include whether one can characterise a group in a given class up to isomorphism by its first-order theory, and whether certain group-theoretic properties can be characterised in a given class of groups in a first-order way.

Let ${\mathcal C}$ be a class of groups.  Let $P$ be a property of groups and let $\psi$ be a sentence: that is, a first-order sentence in the language of groups.  We say that \emph{$\psi$ axiomatises $P$ for ${\mathcal C}$} if for every $G\in {\mathcal C}$, $G$ has property $P$ if and only if $\psi$ is true for $G$.  For instance, the sentence $(\forall g)(\forall h)\ hg= gh$ axiomatises the abelian groups for the class of all groups.  More generally, if $T$ is a set of sentences then \emph{$T$ axiomatises $P$ for ${\mathcal C}$} if for every $G\in {\mathcal C}$, $G$ has property $P$ if and only if every $\psi\in T$ is true for $G$.  Clearly if $\psi$ (resp., $T$) axiomatises $P$ for ${\mathcal C}$ and ${\mathcal C}'$ is a subclass of ${\mathcal C}$ then $\psi$ (resp., $T$) axiomatises $P$ for ${\mathcal C}'$.

We say that \emph{$P$ is relatively elementary for ${\mathcal C}$} if there is a set $T$ of sentences such that $T$ axiomatises $P$ for ${\mathcal C}$.  We say that \emph{$P$ is finitely axiomatisable for ${\mathcal C}$} if there is a sentence $\psi$ such that $\psi$ axiomatises $P$ for ${\mathcal C}$.  Felgner proved that the nonabelian simple groups are finitely axiomatisable for the class of finite groups (see \cite[Sec.\ 5]{wilson94}).  On the other hand, Cornulier and Wilson proved that the nilpotent groups are {\bf not} finitely axiomatisable for the class of finite groups \cite[Thm.\ A]{CW}.

In this paper we consider the property of solvability.  For $n\in \NN$, let $\psi_n$ be the sentence
$$ (\forall g)\ g\neq 1 \implies (\forall h_1,\ldots, h_n)\,(\forall k_1,\ldots, k_n)\ \prod_{i=1}^n [g^{h_i}, g^{k_i}]\neq g. $$
Clearly if $\psi_n$ is true for a group $\Gamma$ then so is $\psi_m$ for any $m\leq n$.  J.~Wilson proved the following theorem \cite[Thm.\ 1]{wilson06}. 

\begin{thm}
\label{thm:wilson}
 The sentence $\psi_{56}$ axiomatises solvability for the class of finite groups.
\end{thm}

\noindent We extend Wilson's result to linear groups.

\begin{thm}
\label{thm:main}
 Solvability is finitely axiomatisable for the class of linear groups.
\end{thm}

\noindent Recall that a group is \emph{linear} if it is isomorphic to a subgroup of $\GL_n(k)$ for some $n\in \NN$ and some field $k$; we do not insist that $G$ is finitely generated and we allow $k$ to have arbitrary characteristic.

Our proof of Theorem~\ref{thm:main} uses the following result.  First we need some notation.  If $\Gamma$ is a group and $g\in \Gamma$ then we define $D_\Gamma(g)= \langle g^\Gamma\rangle$ (here $g^\Gamma$ denotes the conjugacy class of $g$).  We define $B_\Gamma(g)$ to be the centraliser $C_\Gamma(D_\Gamma(g))= C_\Gamma(g^\Gamma)$.

\begin{defn}
\label{defn:B-sequence}
 A \emph{$B$-sequence} is a sequence of groups $\Gamma^{(0)}, \Gamma^{(1)}, \Gamma^{(2)},\ldots, \Gamma^{(m)}$ for some $m\in \NN$ such that for each $0\leq i< m$, one of the following holds:
 \begin{itemize}
  \item[(a)] $\Gamma^{(i+1)}\cong \Gamma^{(i)}$.
  \item[(b)] There exists $g_i\in \Gamma^{(i)}$ such that $\Gamma^{(i+1)}\iso \Gamma^{(i)}/B_{\Gamma^{(i)}}(g_i)$.
 \end{itemize}
\end{defn}

\begin{thm}
\label{thm:B-sequence}
 Let $\Gamma$ be a nonsolvable linear group.  Then there exists a $B$-sequence $\Gamma= \Gamma^{(0)}, \Gamma^{(1)}, \Gamma^{(2)}, \Gamma^{(3)}$ of linear groups such that one of the following holds:
 \begin{itemize}
 \item[(a)] $\Gamma^{(3)}$ is finite and nonsolvable.
 \item[(b)] $\Gamma^{(3)}$ is nontrivial and has no nontrivial abelian normal subgroups.
 \end{itemize}
\end{thm}

\noindent We prove this using the structure theory of linear algebraic groups.

Given Theorem~\ref{thm:B-sequence}, we prove Theorem~\ref{thm:main} using the following ideas.  If $\Gamma$ is a nonsolvable linear group then the linear group $\Gamma^{(3)}$ is the quotient of $\Gamma$ by a definable normal subgroup $\Lambda$ given by one of a finite set of formulas.  There is a sentence $\sigma$ which is true if and only if a group has a nontrivial abelian normal subgroup.  We can modify $\sigma$ to give a formula which, when applied to $\Gamma$, checks whether $\Gamma^{(3)}$ has a nontrivial abelian normal subgroup.  Likewise we can check whether $\psi_{56}$ is true for $\Gamma^{(3)}$.  This allows us to construct a sentence which is true if and only if there exists a $\Lambda$ as above such that $\sigma$ or $\psi_{56}$ is false for $\Gamma/\Lambda$, and $\Gamma$ is nonsolvable if and only if that sentence is true for $\Gamma$.

Recall that the \emph{solvable radical} $R(\Gamma)$ of a group $\Gamma$ is the subgroup generated by the solvable normal subgroups of $\Gamma$.  J.~Wilson found a parameter-free formula $\chi_{\rm finite}(y)$ such that for every finite group $\Gamma$, we have $R(\Gamma)= \{g\in \Gamma\,|\,\mbox{$\chi_{\rm finite}(g)$ is true}\}$ (see Theorem~\ref{thm:finite_solvable_radical} below).  Wilson also found a sequence of words $w_n(x,y)$ such that for any linear group $\Gamma$, the following holds: for any $g\in \Gamma$, $g$ belongs to $R(\Gamma)$ if and only if the formulas $(\forall y)\, w_n(g,y)= 1$ are true for every sufficiently large $n$ \cite[Sec.\ 1, Thm.]{wilson11}.  Our next theorem extends both of these results by showing that a single formula suffices.

\begin{thm}
\label{thm:linear_radical_charsn}
 There is a parameter-free formula $\chi_{\rm lin}(y)$ such that for every linear group $\Gamma$, we have $R(\Gamma)= \{g\in \Gamma\,|\,\mbox{$\chi_{\rm lin}(g)$ is true}\}$.
\end{thm}

Example~\ref{ex:no_psi_non_solvable} below shows that $\psi_n$ does not axiomatise solvability for the class of linear groups for any $n\in \NN$.  More generally, we prove the following result.

\begin{thm}
\label{thm:no_universal}
 There is no universal sentence that axiomatises solvability for the class of finitely generated linear groups.
\end{thm}

We do obtain a positive result if we restrict to a slightly different class of groups.

\begin{thm}
\label{thm:solvability_LAG}
 Let ${\mathcal C}_{\rm alg}$ be the class of linear algebraic groups over an algebraically closed field.  Then $\psi_{56}$ axiomatises solvability for ${\mathcal C}_{\rm alg}$.
\end{thm}

\noindent The proof of Theorem~\ref{thm:solvability_LAG} uses techniques from \cite{martin}, including an application of the first-order Lefschetz principle.

It is well known that solvability is not finitely axiomatisable for the class of all groups.  This follows from a standard ultraproduct argument: if $\psi$ is a sentence that is true for every solvable group then $\psi$ is true for an ultraproduct $\Gamma:= \prod_{\mathcal U} \Gamma_n$ of solvable groups by \L o\'s's Theorem, and we can choose the $\Gamma_n$ to ensure that $\Gamma$ is nonsolvable (see Lemma~\ref{lem:ultraproducts_not_linear}).  It is natural to ask where the dividing line is between situations where solvability is finitely axiomatisable and situations where it is not.  The next result shows there is no analogue of Theorem~\ref{thm:main} for residually finite groups.

\begin{thm}
\label{thm:not_res_finite}
 Solvability is not relatively elementary for the class of topologically finitely generated profinite groups.
\end{thm}

\begin{proof}
 Suppose some set $T$ of sentences axiomatises solvability for topologically finitely generated profinite groups.  Choose a sequence of finite solvable groups $\Gamma_n$ such that the derived length of the $\Gamma_n$ is unbounded.  Set $\Gamma:= \prod_{n= 1}^\infty \Gamma_n$; by Example~\ref{ex:B-failure} below, we can choose the $\Gamma_n$ so that $\Gamma$ is topologically finitely generated.  Now $\Gamma$ is nonsolvable, so there exists $\psi\in T$ such that $\neg \psi$ is true for $\Gamma$.  By work of Feferman and Vaught (see \cite[Thm.~3.12]{block}), there exists $N\in \NN$ such that $\neg \psi$ is true for $\prod_{n= 1}^N \Gamma_n$.  But $\prod_{n= 1}^N \Gamma_n$ is finite and solvable, a contradiction.
\end{proof}

The paper is set out as follows.  Section~\ref{sec:prelim} contains some preliminary material, and in Section~\ref{sec:core} we study the properties of the subgroups $D_\Gamma(g)$ and $B_\Gamma(g)$ for an arbitrary group $\Gamma$.  We prove Theorems~\ref{thm:B-sequence}, \ref{thm:main}, \ref{thm:linear_radical_charsn} and \ref{thm:solvability_LAG} in Sections~\ref{sec:B-sequence_proof}, \ref{sec:main_proof}, \ref{sec:proof_solvable_radical} and \ref{sec:proof_LAG}, respectively.  Given Theorem~\ref{thm:linear_radical_charsn}, the sentence $(\forall y)\,\chi_{\rm lin}(y)$ axiomatises solvability for the class of linear groups; nonetheless we give a separate proof of Theorem~\ref{thm:main}, which yields a shorter and more explicit sentence.  In Section~\ref{sec:universal} we consider axiomatisability by universal sentences, and we prove Theorem~\ref{thm:no_universal}.  We finish with a brief discussion of profinite groups in Section~\ref{sec:profinite}.

Theorems~\ref{thm:main} and \ref{thm:B-sequence} were obtained using generative AI.  We give details in Appendix~\ref{app:AI}.

\section{Preliminaries}
\label{sec:prelim}

If $\Gamma$ is a group and $g,h\in \Gamma$ then we write $g^h$ for $h^{-1}gh$ and $[g,h]$ for $g^{-1}h^{-1}gh$.  Given $\Lambda\leq \Gamma$ and $S\subseteq \Gamma$, we write $C_\Lambda(S)$ for the centraliser of $S$ in $\Lambda$.  For a very brief introduction to the model theory we need, see \cite[Sec.\ 2]{martin}; Marker's book \cite{marker} gives much more detail.  Let ${\mathcal L}$ be a language.  An ${\mathcal L}$-sentence $\psi$ is \emph{universal} if it has the form $(\forall x_1)\ldots (\forall x_t)\, \phi(x_1,\ldots, x_t)$ for some $t\in \NN$ and some quantifier-free formula $\phi$.  If $\psi$ is universal and $\psi$ is true for an ${\mathcal L}$-structure $M$ then $\psi$ is true for any substructure of $M$ (see \cite[Sec.\ 2.3]{marker}).  By an ultrafilter ${\mathcal U}$ on a set $A$ we mean a nonprincipal ultrafilter.  If $(M_a)_{a\in A}$ is a family of ${\mathcal L}$-structures indexed by a set $A$ then we can form the ultraproduct $\prod_{\mathcal U} M_a$.  Below we use \L o\'s's Theorem \cite[Exercise 2.5.19]{marker}: this says that for any ${\mathcal L}$-sentence $\psi$, $\psi$ is true for $\prod_{\mathcal U} M_a$ if and only if the set $\{a\in A\,|\,\mbox{$\psi$ is true for $M_a$}\}$ belongs to ${\mathcal U}$.  We work mainly with the language of groups ${\mathcal L}_{\rm gp}$; by ``sentence'' we mean ``${\mathcal L}_{\rm gp}$-sentence'' and by ``formula'' we mean ``${\mathcal L}_{\rm gp}$-formula'', unless otherwise specified.  In Section~\ref{sec:proof_LAG} we also work with the language of rings ${\mathcal L}_{\rm ring}$.

If $\Gamma$ is a group then we write $D^r(\Gamma)$ for the $r$th term of the derived series of $\Gamma$, and when $\Gamma$ is solvable we denote the derived length of $\Gamma$ by ${\rm Der}(\Gamma)$.  For each $m\in \NN$ there is a universal sentence $\lambda_m$ such that for any group $\Gamma$, ${\rm Der}(\Gamma)\leq m$ if and only if $\lambda_m$ is true for $\Gamma$ (see \cite[12.83, 14.65]{neumann}).  This shows that nonsolvability is relatively elementary for the class of all groups: it is axiomatised by $\{\neg \lambda_m\,|\,m\in \NN\}$.

If $\Gamma$ is a group then $R(\Gamma)= \{g\in \Gamma\,|\,\mbox{$D_\Gamma(g)$ is solvable}\}$. If $f\colon \Gamma\to \Lambda$ is a group epimorphism then $f(R(\Gamma))\subseteq R(\Lambda)$.

\begin{lem}
\label{lem:normal_abelian}
 Let $\Gamma$ be a group and suppose $R(\Gamma)\neq 1$.  Then $\Gamma$ has a nontrivial abelian normal subgroup.
\end{lem}

\begin{proof}
 Take $1\neq g\in R(\Gamma)$.  Then $D_\Gamma(g)$ is solvable of derived length $t\geq 1$, say; the nontrivial abelian group $D^{t-1}(D_\Gamma(g))$ is characteristic in $D_\Gamma(g)$, so it is normal in $\Gamma$.
\end{proof}

\begin{lem}
\label{lem:derived_length}
 There is a function $f\colon \NN\to \NN$ such that for all $n\in \NN$, if $k$ is a field and $G$ is a solvable subgroup of $\GL_n(k)$ then ${\rm Der}(G)\leq f(n)$.
\end{lem}

\begin{proof}
 See \cite[Introduction]{newman}.
\end{proof}

\begin{lem}
\label{lem:ultraproducts_not_linear}
 Let $\Gamma_1, \Gamma_2,\ldots$ be solvable groups, let ${\mathcal U}$ be an ultrafilter on $\NN$ and let $\Gamma= \prod_{\mathcal U} \Gamma_n$.  Set $d_n= {\rm Der}(\Gamma_n)$ for each $n\in \NN$.
 \begin{itemize}
  \item[(a)] Suppose $d_n\to \infty$ as $n\to \infty$.  Then $\prod_{\mathcal U} \Gamma_n$ is nonsolvable.
  \item[(b)] Suppose $\Gamma$ is nonsolvable.  Then $\Gamma$ is not linear.
 \end{itemize}
\end{lem}

\begin{proof}
 Let $m\in \NN$.  Set
 $$ A_m= \{n\in \NN\,|\,d_n\leq m\}= \{n\in \NN\,|\,\mbox{$\lambda_m$ is true for $\Gamma_n$}\}. $$
 We have ${\rm Der}(\Gamma)\leq m$ if and only if $\lambda_m$ is true for $\Gamma$, and this is the case if and only if $A_m\in {\mathcal U}$ by \L o\'s's Theorem.  If $d_n\to \infty$ as $n\to \infty$ then $A_m$ is finite for every $m\in \NN$, so no $A_m$ belongs to ${\mathcal U}$.  This proves (a).
 
 To prove (b), it is enough by Lemma~\ref{lem:derived_length} to show that $\Gamma$ contains solvable subgroups of arbitrarily large derived length.  So let $m\in \NN$.  Since $\Gamma$ is nonsolvable, $\NN\setminus A_m$ belongs to ${\mathcal U}$.  Define groups $\Gamma_n^{(m)}$ for $n\in \NN$ by $\Gamma_n^{(m)}= D^{d_n- m}(\Gamma_n)$ if $n\not\in A_m$ and $\Gamma_n^{(m)}= \Gamma_n$ if $n\in A_m$.  Then for each $n\not\in A_m$ we have ${\rm Der}(\Gamma_n^{(m)})= m$, so $\lambda_m$ is true for $\Gamma_n^{(m)}$ but $\lambda_{m-1}$ is not.  Set $\Gamma(m)= \prod_{\mathcal U} \Gamma_n^{(m)}$; we identify $\Gamma(m)$ with a subgroup of $\Gamma$.  It follows from \L o\'s's Theorem that $\lambda_m$ is true for $\Gamma(m)$ but $\lambda_{m-1}$ is not, so ${\rm Der}(\Gamma(m))= m$, as required. 
\end{proof}

We finish the section by considering some examples involving the $\psi_n$ for various groups.

\begin{ex}
\label{ex:no_psi_non_solvable}
 Let $\Gamma$ be a group.  If $\psi_n$ is false for $\Gamma$ for some $n\in \NN$ then $\Gamma$ is nonsolvable.  For there exist $1\neq g\in \Gamma$ and $h_1,\ldots, h_n, k_1,\ldots, k_n\in \Gamma$ such that $g= \prod_{i= 1}^n [g^{h_i}, g^{k_i}]$, so $D_\Gamma(g)$ is perfect and is therefore nonsolvable.
 
 We deduce that every $\psi_n$ is true for the free group $F_2$.  For if $\Lambda$ is a nontrivial subgroup of $F_2$ then $\Lambda$ is free, so $\Lambda$ has nontrivial abelianisation; hence $\Lambda$ cannot be perfect.  This shows that $\psi_n$ does not axiomatise solvability for linear groups for any $n\in \NN$.
\end{ex}

\begin{ex}
\label{ex:product}
 Choose a sequence of finite solvable groups $\Gamma_1, \Gamma_2,\ldots$ such that ${\rm Der}(\Gamma_n)\to \infty$ as $n\to \infty$.  Let $\Gamma$ be the profinite group $\prod_{m= 1}^\infty \Gamma_m$.  Then clearly $\Gamma$ is not solvable, but $\psi_n$ is true for $\Gamma$ for all $n\in \NN$.  To see this, suppose $\psi_n$ is false for $\Gamma$ for some $n\in \NN$.  Then there exists $1\neq g\in \Gamma$ and there exist $h_1,\ldots, h_n, k_1,\ldots, k_n\in \Gamma$ such that $\prod_{i= 1}^n [g^{h_i}, g^{k_i}]= g$.  Let $\pi_m\colon \Gamma\to \Gamma_m$ be the canonical projection.  Choose $m\in \NN$ such that $\pi_m(g)\neq 1$.  We have $\prod_{i= 1}^n[\pi_m(g)^{\pi_m(h_i)}, \pi_m(g)^{\pi_m(k_i)}]= \pi_m(g)$, so $\psi_n$ is false for $\Gamma_m$.  But then $\Gamma_m$ is nonsolvable by Example~\ref{ex:no_psi_non_solvable}, a contradiction.
\end{ex}

\begin{ex}
\label{ex:SL2}
 If $\Gamma$ is a group, $g\in \Gamma$ and $\{[g^h, g^k]\,|\,h,k\in \Gamma\}$ generates $\Gamma$ then $g$ is a product of elements of the form $[g^h, g^k]$, so $\psi_n$ is false for $\Gamma$ for some $n\in \NN$.  This is the case when, for example, $\Gamma$ is quasisimple.  To see this, take $g\in \Gamma\backslash Z(\Gamma)$, and let $\pi\colon \Gamma\to \Gamma/Z(\Gamma)$ be the canonical projection.  Then $\pi(g)$ is a nontrivial element of the simple group $\Gamma/Z(\Gamma)$, so there exists $h\in \Gamma$ such that $[\pi(g), \pi(g)^{\pi(h)}]\neq 1$.  Thus $[g, g^h]\not\in Z(\Gamma)$, and since $\Gamma$ is quasisimple, it follows that $\langle [g, g^h]^\Gamma\rangle= \Gamma$. 
 
 For instance, let $k$ be a field such that $|k|> 3$.  Then $\SL_2(k)$ and $\PSL_2(k)$ are quasisimple.  We show that $\psi_2$ is false for both these groups.  First consider $\SL_2(k)$.  Pick $t\in k^*$ such that $t\neq \pm 1$ and let $g= \left(\begin{array}{cc} t & 0 \\0 & t^{-1} \end{array}\right)$.  If $g'\in \SL_2(k)$ and ${\rm trace}(g')= t+ t^{-1}$ then $g'\in g^{\SL_2(k)}$.  Set $S= \{[h,m]\,|\,h,m\in g^{\SL_2(k)}\}$.  Now $g^{\SL_2(k)}$ contains every element of the form $\left(\begin{array}{cc} t & a \\0 & t^{-1} \end{array}\right)$ and $\left(\begin{array}{cc} t & 0 \\b & t^{-1} \end{array}\right)$ for $a,b\in k$.  Set
 $$ m_1= \left[\left(\begin{array}{cc} t & 0 \\0 & t^{-1} \end{array}\right), \left(\begin{array}{cc} t & a \\0 & t^{-1} \end{array}\right)\right]= \left(\begin{array}{cc} 1 & (t^{-1}- t^{-3})a \\0 & 1\end{array}\right)\in S $$
 and
 $$ m_2= \left[\left(\begin{array}{cc} t & 0 \\0 & t^{-1} \end{array}\right), \left(\begin{array}{cc} t & 0 \\b & t^{-1} \end{array}\right)\right]= \left(\begin{array}{cc} 1 & 0 \\(t- t^3)b & 1\end{array}\right)\in S. $$
 Then $m_1m_2\in S\cdot S$ and ${\rm trace}(m_1m_2)= 2+ (t- t^3)(t^{-1}- t^{-3})ab$.  By choosing $a$ and $b$ suitably, we can arrange that ${\rm trace}(m_1m_2)= t+ t^{-1}$, which implies that $m_1m_2\in g^{\SL_2(k)}$.  It follows that $g\in S\cdot S$, so $\psi_2$ is false for $\SL_2(k)$.

 Let $\pi\colon \SL_2(k)\to \PSL_2(k)$ be the canonical projection.  By the argument above, there exist $g\in \SL_2(k)\backslash \{\pm I\}$ and $h_1, h_2, k_1, k_2\in \SL_2(k)$ such that $g=\prod_{i= 1}^2 [g^{h_i}, g^{k_i}]$.  Then $\pi(g)=\prod_{i= 1}^2 [\pi(g)^{\pi(h_i)}, \pi(g)^{\pi(k_i})]$.  Since $\pi(g)\neq 1$, it follows that $\psi_2$ is false for $\PSL_2(k)$.
\end{ex}

\section{Core nonsolvable elements}
\label{sec:core}

We now cover some technical results we need to prove Theorem~\ref{thm:B-sequence}.  We introduce the notion of a core nonsolvable element, which will help us establish that certain quotients of a nonsolvable group remain nonsolvable.  Until the end of the section, $\Gamma$ denotes an arbitrary group.  Recall the definitions of $D_\Gamma(g)$ and $B_\Gamma(g)$ from Section~\ref{sec:intro}.  We use the following facts repeatedly.  First, if $g\in \Gamma$ and $h\in D_\Gamma(g)$ then $D_\Gamma(h)\subseteq D_\Gamma(g)$.  Second, if $f\colon \Gamma\to \Lambda$ is an epimorphism of groups and $g\in \Gamma$ then $f(D_\Gamma(g))= D_\Lambda(f(g))$.

\begin{lem}
\label{lem:hall}
 Let $\Lambda$ be a group with normal subgroup $\Delta$.  Let $A$ be a subgroup of ${\rm Aut}(\Lambda)$ such that $A$ fixes $\Delta$ pointwise and acts trivially on $\Lambda/\Delta$.  Then $A$ is abelian.
\end{lem}

\begin{proof}
 This follows from results on stability results for chains of subgroups: see \cite[Introduction]{hall}.  For the convenience of the reader we give a proof.  Let $g\in \Lambda$ and let $a,b\in A$.  There exist $m_1, m_2, n_1, n_2\in \Delta$ such that $a\cdot g= m_1g= gm_2$ and $b\cdot g= n_1g= gn_2$.  Then $a^{-1}\cdot g= m_1^{-1}g= gm_2^{-1}$ and $b^{-1}\cdot g= n_1^{-1}g= gn_2^{-1}$, so
 $$ (a^{-1}b^{-1}ab)\cdot g= (a^{-1}b^{-1}a)\cdot (gn_2)= (a^{-1}b^{-1})\cdot (m_1gn_2)= a^{-1}\cdot (m_1gn_2^{-1}n_2)= (m_1m_1^{-1}g)= g, $$
 so $[a, b]= {\rm Id}_\Lambda$.
\end{proof}

\begin{lem}
\label{lem:DB_good}
 Let $g\in \Gamma$ and suppose $D_\Gamma(g)$ is nonsolvable.  Then $D_\Gamma(g)/(D_\Gamma(g)\cap B_\Gamma(g))$ and $\Gamma/B_\Gamma(g)$ are nonsolvable.
\end{lem}

\begin{proof}
  Since $D_\Gamma(g)\cap B_\Gamma(g)= Z(D_\Gamma(g))$, it follows that $D_\Gamma(g)/(D_\Gamma(g)\cap B_\Gamma(g))$ is nonsolvable.  But $D_\Gamma(g)/(D_\Gamma(g)\cap B_\Gamma(g))$ embeds in $\Gamma/B_\Gamma(g)$, so $\Gamma/B_\Gamma(g)$ is nonsolvable.
\end{proof}

\begin{defn}
 Let $g\in \Gamma$.  We call $g$ a \emph{core nonsolvable element of $\Gamma$} if $D_\Gamma(g)$ is nonsolvable and for every $\Lambda\unlhd \Gamma$, either $C_{D_\Gamma(g)}(\Lambda)= D_\Gamma(g)$ or $C_{D_\Gamma(g)}(\Lambda)$ is solvable.  We call $g$ a \emph{strong core nonsolvable element of $\Gamma$} if $D_\Gamma(g)$ is nonsolvable and for every $1\neq \Lambda\unlhd \Gamma$, $C_{D_\Gamma(g)}(\Lambda)$ is solvable.
\end{defn}

\noindent It is clear that if $g$ is a strong core nonsolvable element of $\Gamma$ then $g$ is a core nonsolvable element and $B_\Gamma(g)= 1$; in particular, $Z(\Gamma)= 1$.

\begin{lem}
\label{lem:quot_nonsolv}
 Let $g\in \Gamma$ be a strong core nonsolvable element.  Let $1\neq \Lambda\unlhd \Gamma$, let $\Gamma^{(1)}= \Gamma/C_\Gamma(\Lambda)$ and let $\pi\colon \Gamma\to \Gamma^{(1)}$ be the canonical projection.  Then $D_{\Gamma^{(1)}}(\pi(g))$ is nonsolvable.  In particular, $\Gamma^{(1)}$ is nonsolvable.
\end{lem}

\begin{proof}
 We have $D_{\Gamma^{(1)}}(\pi(g))= \pi(D_\Gamma(g))\cong D_\Gamma(g)/C_{D_\Gamma(g)}(\Lambda)$, and this is nonsolvable because $C_{D_\Gamma(g)}(\Lambda)$ is solvable but $D_\Gamma(g)$ is not.  Hence $\Gamma^{(1)}$ is also nonsolvable.
\end{proof}

\begin{prop}
\label{prop:quotient_core}
 Let $g\in \Gamma$ be a core nonsolvable element.  Let $\Gamma^{(1)}= \Gamma/B_\Gamma(g)$ and let $\pi\colon \Gamma\to \Gamma^{(1)}$ be the canonical projection.  Then $\pi(g)$ is a strong core nonsolvable element of $\Gamma^{(1)}$.  In particular, $\Gamma^{(1)}$ is nonsolvable.
\end{prop}

\begin{proof}
 Let $\Lambda_1\unlhd \Gamma^{(1)}$, and suppose $C_{D_{\Gamma^{(1)}}(\pi(g))}(\Lambda_1)$ is nonsolvable.  We show that $\Lambda_1= 1$.  Set $\Lambda= \pi^{-1}(\Lambda_1)$ and set $\Sigma= \pi^{-1}\left(C_{D_{\Gamma^{(1)}}(\pi(g))}(\Lambda_1)\right)\cap D_\Gamma(g)$.  Then $\pi(\Sigma)= C_{D_{\Gamma^{(1)}}(\pi(g))}(\Lambda_1)$ since $\pi(D_\Gamma(g))= D_{\Gamma^{(1)}}(\pi(g))$; in particular, $\Sigma$ is nonsolvable.  Now $\Sigma$ acts trivially on $B_\Gamma(g)$ and the induced action of $\Sigma$ on $\Lambda/B_\Gamma(g)\iso \Lambda_1$ is also trivial.  Hence $\Sigma/C_{\Sigma}(\Lambda)$, which is isomorphic to the image of $\Sigma$ in ${\rm Aut}(\Lambda)$, is abelian by Lemma~\ref{lem:hall}.  Since $\Sigma$ is nonsolvable, $C_{\Sigma}(\Lambda)$ must therefore be nonsolvable, so $C_{D_\Gamma(g)}(\Lambda)$ is nonsolvable.  But $g$ is a core nonsolvable element of $\Gamma$, so $D_\Gamma(g)$ centralises $\Lambda$.  Thus $\Lambda\subseteq B_\Gamma(g)$ and $\Lambda_1= \pi(\Lambda)= 1$, as required.  It follows from Lemma~\ref{lem:DB_good} that $D_{\Gamma^{(1)}}(\pi(g))$ is nonsolvable.  We conclude that $\pi(g)$ is a strong core nonsolvable element of $\Gamma^{(1)}$.  The final assertion is immediate.
\end{proof}

\section{Proof of Theorem~\ref{thm:B-sequence}}
\label{sec:B-sequence_proof}

We refer the reader to \cite{humphreys} or \cite{springer} for background information on linear algebraic groups.  If $A$ is a subset of an affine variety $X$ then $\ovl{A}$ denotes the Zariski closure of $A$ in $X$.  If $H$ is a linear algebraic group then we denote the unipotent radical of $H$ by $R_u(H)$; recall that this is the largest closed connected normal unipotent subgroup of $H$.  It is standard to define the solvable radical of $H$ to be the largest closed connected normal solvable subgroup of $H$, and to denote this by $R(H)$.  We warn the reader that this does {\bf not} always coincide with the solvable radical as defined earlier, as the latter need not be connected.  We will write $R(H)$ to mean the solvable radical of $H$ in the sense of Section~\ref{sec:intro}; then $R(H)^0$ is the largest closed connected normal solvable subgroup of $H$.

Recall that $H$ is said to be \emph{reductive} if $R_u(H)= 1$ (we allow reductive groups to be nonconnected).  The quotient group $H/R_u(H)$ is reductive.  If $H$ is connected and reductive then $R(H)= Z(H)$.

Let $\Gamma$ be a group.  We define a \emph{Zariski envelope} for $\Gamma$ to be a linear algebraic group $H$ over an algebraically closed field together with an embedding of $\Gamma$ as a dense subgroup of $H$.  We suppress explicit mention of the embedding and we identify $\Gamma$ with its image in $H$.  Clearly any linear group has a Zariski envelope.  We define $\Gamma^0:= H^0\cap \Gamma$ and $R_u(\Gamma):= R_u(H)\cap \Gamma$; these depend on the choice of $H$.  Note that $\ovl{\Gamma^0}= H^0$ but $R_u(\Gamma)$ need not be dense in $R_u(H)$; for instance, it can happen that $R_u(\Gamma)$ is trivial but $R_u(H)$ is not (let $\Gamma= \left\langle\left(\begin{array}{cc} 2 & 1 \\ 0 & 2 \end{array}\right)\right\rangle\leq \GL_2(\CC)$ and take $H\cong \CC^*\ltimes \CC$ to be the Zariski closure of $\Gamma$, for example).

Let $H$ be a Zariski envelope for $\Gamma$.  If $N$ is a closed normal subgroup of $H$ and $\Gamma\cap N= 1$ then $\Gamma$ embeds in $H/N$, so $H/N$ is also a Zariski envelope for $\Gamma$.  We define a subgroup $\Lambda$ of $\Gamma$ to be \emph{saturated} if $\Gamma\cap \ovl{\Lambda}= \Lambda$.  For example, if $M$ is a closed subgroup of $H$ then $\Gamma\cap M$ is a saturated subgroup of $\Gamma$; in particular, if $S\subseteq H$ then $C_\Gamma(S)= C_H(S)\cap \Gamma$ is saturated.  If $\Lambda$ is a saturated normal subgroup of $\Gamma$ then we may regard $H/\ovl{\Lambda}$ as a Zariski envelope for $\Gamma/\Lambda$.  Hence if $g\in \Gamma$ then $\Gamma/B_\Gamma(g)$ has $H/C_H(D_\Gamma(g))$ as a Zariski envelope.  The subgroup $[\Gamma, \Gamma]$ is dense in $[H, H]$: for the image of $\Gamma$ in $H/\ovl{[\Gamma, \Gamma]}$ is abelian, so the image of $H$ in $H/\ovl{[\Gamma, \Gamma]}$ is abelian because $\Gamma$ is dense in $H$.

\begin{lem}
\label{lem:cyclic_subgroup}
 Suppose $\Gamma$ is a nonsolvable linear group.  Then there exists $g\in \Gamma$ such that $D_\Gamma(g)$ is nonsolvable.
\end{lem}

\begin{proof}
 Suppose first that $\Gamma$ is finite.  We use induction on $|\Gamma|$.  Pick $g\in \Gamma\backslash Z(\Gamma)$.  If $D_\Gamma(g)$ is nonsolvable then we are done.  Otherwise let $\Lambda= \Gamma/D_\Gamma(g)$ and let $\pi\colon \Gamma\to \Lambda$ denote the canonical projection.  Then $\Lambda$ is nonsolvable, so by induction there exists $h\in \Gamma$ such that $D_\Lambda(\pi(h))$ is nonsolvable.  It follows that $D_\Gamma(h)$ is nonsolvable, so we are done.
 
 Now suppose $\Lambda:= \Gamma/\Gamma^0$ is nonsolvable.  Let $\pi\colon \Gamma\to \Lambda$ denote the canonical projection.  By the finite case, there exists $h\in \Gamma$ such that $D_\Lambda(\pi(h))$ is nonsolvable.  It follows that $D_\Gamma(h)$ is nonsolvable, so we are done.
 
 To complete the proof, it's enough to deal with the case when $\Gamma^0$ is nonsolvable.  Let $\pi\colon H^0\to H^0/R_u(H^0)$ be the canonical projection.  If $\Gamma^0$ is nonsolvable then we can pick $g\in \Gamma^0$ such that $\pi(g)\not\in Z(\pi(H^0))$.  Then $\ovl{D_{\pi(\Gamma^0)}(\pi(g))}$ is a normal subgroup of $\pi(H^0)$ which is not contained in $Z(\pi(H^0))$, so $\ovl{D_{\pi(\Gamma^0)}(\pi(g))}$ is nonsolvable, so $D_{\pi(\Gamma^0)}(\pi(g))$ is nonsolvable.  Hence $D_\Gamma(g)$ is nonsolvable.
\end{proof}

\begin{rem}
 It follows from Lemma~\ref{lem:cyclic_subgroup} that if $\Gamma$ is a linear group then $R(\Gamma)$ is solvable.  
\end{rem}

\begin{lem}
\label{lem:cyclic_quotient}
 Suppose $\Gamma$ is a linear group.  Let $\Lambda\unlhd \Gamma$ and suppose $\Gamma/C_\Gamma(\Lambda)$ is nonsolvable.  Then there exists $g\in \Lambda$ such that $\Gamma/B_\Gamma(g)$ is nonsolvable.
\end{lem}

\begin{proof}
 Let $H$ be a Zariski envelope for $\Gamma$.  Since $C_\Gamma(\Lambda)$ is saturated, $\Gamma/C_\Gamma(\Lambda)$ embeds in $H/C_H(\Lambda)$, so $H/C_H(\Lambda)$ is nonsolvable.  By the descending chain property for closed subsets of $H$, there exist $g_1,\ldots, g_t\in \Lambda$ for some $t\in \NN$ such that $C_H(\Lambda)= \bigcap_{i= 1}^ t C_H(g_i^\Gamma)$.  Now $H/C_H(\Lambda)$ embeds in $\prod_{i= 1}^t H/C_H(g_i^\Gamma)$, so $H/C_H(g_j^\Gamma)$ is nonsolvable for some $1\leq j\leq t$.  Since the image of $\Gamma/B_\Gamma(g_j)$ is dense in $H/C_H(g_j^\Gamma)$, it follows that $\Gamma/B_\Gamma(g_j)$ is not solvable.
\end{proof}

\begin{prop}
\label{prop:cores_exist}
 Let $\Gamma$ be a nonsolvable linear group.
 \begin{itemize}
  \item[(a)] Let $h\in \Gamma$ such that $D_\Gamma(h)$ is nonsolvable.  Then there exists $g\in D_\Gamma(h)$ such that $g$ is a core nonsolvable element of $\Gamma$.
   \item[(b)] $\Gamma$ has a core nonsolvable element.
  \end{itemize}
\end{prop}

\begin{proof}
 (a) Choose a Zariski envelope $H$ for $\Gamma$.  The set $A$ of all $b\in D_\Gamma(h)$ such that $D_\Gamma(b)$ is nonsolvable is nonempty, since $h\in A$.  By the descending chain condition on closed subgroups of $H$, we can choose $g\in A$ such that $\ovl{D_\Gamma(g)}$ is minimal.  We show that $g$ is a core nonsolvable element of $\Gamma$.
 
 Let $\Lambda\unlhd \Gamma$ and suppose $C_{D_\Gamma(g)}(\Lambda)$ is nonsolvable.  By Lemma~\ref{lem:cyclic_subgroup} (applied to $D_\Gamma(g)$) there exists $m\in C_{D_\Gamma(g)}(\Lambda)$ such that $D_{C_{D_\Gamma(g)}(\Lambda)}(m)$ is nonsolvable.  Then $D_\Gamma(m)$ is nonsolvable and $D_\Gamma(m)\subseteq D_\Gamma(g)$.  Moreover, since $m$ centralises $\Lambda$ and $\Lambda\unlhd \Gamma$, $D_\Gamma(m)$ centralises $\Lambda$.  The minimality hypothesis implies that $\ovl{D_\Gamma(m)}= \ovl{D_\Gamma(g)}$, so $D_\Gamma(g)$ centralises $\Lambda$.  This proves (a).  Part (b) now follows from (a) and Lemma~\ref{lem:cyclic_subgroup}.
\end{proof}

\begin{prop}
\label{prop:finite-index_abelian}
 Suppose $\Gamma$ is a nonsolvable linear group and let $\Lambda$ be a finite-index abelian normal subgroup of $\Gamma$.  Then there exists $g\in \Gamma$ such that $\Gamma/B_\Gamma(g)$ is nonsolvable and finite.
\end{prop}

\begin{proof}
 Suppose first that $C_\Gamma(\Lambda)$ is nonsolvable.  By Lemma~\ref{lem:cyclic_subgroup} there exists $g\in C_\Gamma(\Lambda)$ such that $D_{C_\Gamma(\Lambda)}(g)$ is nonsolvable.  Then $D_\Gamma(g)$ is also nonsolvable, so $\Gamma/B_\Gamma(g)$ is nonsolvable by Lemma~\ref{lem:DB_good}.  To finish, observe that $\Lambda\subseteq B_\Gamma(g)$ because $g^\Gamma\subseteq C_\Gamma(\Lambda)$, so $\Gamma/B_\Gamma(g)$ is finite.
 
 So suppose instead that $C_\Gamma(\Lambda)$ is solvable.  Then $\Gamma/C_\Gamma(\Lambda)$ is nonsolvable, so by Lemma~\ref{lem:cyclic_quotient} there exists $g\in \Lambda$ such that $\Gamma/B_\Gamma(g)$ is nonsolvable.  Since $D_\Gamma(g)\subseteq \Lambda$ and $\Lambda$ is abelian, $\Lambda$ is contained in $B_\Gamma(g)$, so $\Gamma/B_\Gamma(g)$ is finite.
\end{proof}

\begin{prop}
\label{prop:red}
 Let $\Gamma$ be a linear group with Zariski envelope $H$.  Suppose $H^0$ is reductive and noncommutative.  Then there exists $g\in \Gamma^0$ such that $\Gamma/B_\Gamma(g)$ is nontrivial and has no nontrivial abelian normal subgroups.
\end{prop}

\begin{proof}
 Since $\Gamma^0$ is dense in $H^0$, $[\Gamma^0, \Gamma^0]$ is dense in $[H^0, H^0]$.  Let $H_1,\ldots, H_r$ be the simple factors of $[H^0, H^0]$.  We can choose $g\in [\Gamma^0, \Gamma^0]$ such that $g$ does not belong to any subgroup that is the product of at most $r- 1$ of the $H_i$.  It follows that $\ovl{D_\Gamma(g)}= [H^0, H^0]$.  Set $N= C_H(D_\Gamma(g))= C_H([H^0, H^0])$; then $H/N$ is a Zariski envelope for $\Gamma_1:= \Gamma/B_\Gamma(g)$.  Let $\pi\colon H\to H/N$ be the canonical projection.  We show that $\Gamma_1$ has no nontrivial abelian normal subgroups.
 
 Suppose $\Lambda_1$ is an abelian normal subgroup of $\Gamma_1$.  Then $\ovl{\Lambda_1}$ is an abelian normal subgroup of $\pi(H)$.  Now $\pi(H^0)$ is semisimple because $Z(H^0)\subseteq N$, so $\pi(H^0)\cap \ovl{\Lambda_1}$ is finite, so $\Lambda_1$ is finite.  Hence $\pi(H^0)$ centralises $\Lambda_1$.  Set $\Lambda= \pi^{-1}(\Lambda_1)$.  Now $[H^0, H^0]$ centralises $N$ and acts trivially on $\Lambda/N\cong \Lambda_1$, so by Lemma~\ref{lem:hall}, the image of $[H^0, H^0]$ in ${\rm Aut}(\Lambda)$ is abelian.  But $[H^0, H^0]$ is perfect, so $[H^0, H^0]$ must centralise $\Lambda$.  Finally, $D_\Gamma(g)$ is contained in $[H^0, H^0]$, so $\Lambda\subseteq B_\Gamma(g)$.  Hence $\Lambda_1= \pi(\Lambda)= 1$, as required.
\end{proof}

\begin{prop}
\label{prop:2-3}
 Let $\Gamma^{(1)}$ be a linear group, and suppose $\Gamma^{(1)}$ has a strong core nonsolvable element $g'$.  Then there is a $B$-sequence $\Gamma^{(1)}, \Gamma^{(2)}, \Gamma^{(3)}$ such that (a) $\Gamma^{(3)}$ is finite and nonsolvable, or (b) $\Gamma^{(3)}$ is nontrivial and has no nontrivial abelian normal subgroups.
\end{prop}

\begin{proof}
 Choose a Zariski envelope $H_1$ for $\Gamma^{(1)}$ such that $\dim(H_1)$ is as small as possible.  If $H_1$ is reductive then set $\Gamma^{(2)}= \Gamma^{(1)}$ and $H_2= H_1$.  Otherwise, $R_u(H_1)\neq 1$ by hypothesis, so $\dim(Z(R_u(H_1))> 0$ \cite[Sec.\ 17., Exercise\ 5]{humphreys}.  If $Z(R_u(H_1))^0\cap \Gamma= 1$ then $\Gamma^{(1)}$ embeds in $H_1/Z(R_u(H_1))^0$, which contradicts the minimality of $\dim(H_1)$.  So choose $1\neq g_1\in Z(R_u(H_1))^0\cap \Gamma$ and set $\Gamma^{(2)}= \Gamma^{(1)}/B_{\Gamma^{(1)}}(g_1)$ and $H_2= H_1/C_{H_1}(D_{\Gamma^{(1)}}(g_1))$.  Then $\Gamma^{(2)}$ is nonsolvable by Lemma~\ref{lem:quot_nonsolv} (applied to $g'$).  Now $D_{\Gamma^{(1)}}(g_1)\subseteq Z(R_u(H_1))$, so $R_u(H_1)\subseteq C_{H_1}(D_{\Gamma^{(1)}}(g_1))$.  Thus $H_2$ is a quotient of the reductive group $H_1/R_u(H_1)$, which means $H_2$ is reductive; moreover, $H_2$ is a Zariski envelope for $\Gamma^{(2)}$ by construction.
 
 We now have a nonsolvable linear group $\Gamma^{(2)}$ with a reductive Zariski envelope $H_2$.  If $H_2^0$ is commutative then $(\Gamma^{(2)})^0$ is a finite-index abelian normal subgroup of $\Gamma^{(2)}$, so by Proposition~\ref{prop:finite-index_abelian} there exists $g_2\in \Gamma^{(2)}$ such that $\Gamma^{(3)}:= \Gamma^{(2)}/B_{\Gamma^{(2)}}(g_2)$ is nonsolvable and finite.  If $H_2^0$ is noncommutative then by Proposition~\ref{prop:red} there exists $g_2\in \Gamma^{(2)}$ such that $\Gamma^{(3)}:= \Gamma^{(2)}/B_{\Gamma^{(2)}}(g_2)$ is nontrivial and has no nontrivial abelian normal subgroups.  This completes the proof.
\end{proof}

\begin{proof}[Proof of Theorem~\ref{thm:B-sequence}]
 By Proposition~\ref{prop:cores_exist}(b), $\Gamma$ has a core nonsolvable element $g$.  Let $\Gamma^{(1)}= \Gamma/B_\Gamma(g)$ and let $g'$ be the image of $g$ in $\Gamma^{(1)}$.  Then $g'$ is a strong core nonsolvable element of $\Gamma^{(1)}$ by Proposition~\ref{prop:quotient_core}.  The result now follows from Proposition~\ref{prop:2-3}.
\end{proof}

\section{Proof of Theorem~\ref{thm:main}}
\label{sec:main_proof}

We describe some standard constructions which allow us to check whether a certain sentence is true not for $\Gamma$ itself, but for the quotient of $\Gamma$ by a definable normal subgroup.  Let $y$ be a variable and let ${\mathbf x}= (x_1,\ldots, x_s)$ be a tuple of variables.  We consider formulas of the form $\delta({\mathbf x}, y)$ with free variables $x_1,\ldots, x_s,y$; we write ${\mathbf x}$ for $(x_1,\ldots, x_s)$ and we allow $s$ to be 0.  For any group $\Gamma$ and any tuple ${\mathbf a}= a_1,\ldots, a_s$ from $\Gamma$, we obtain a definable subset $D_\delta({\mathbf a})$ of $\Gamma$ given by
$$ D_\delta({\mathbf a})= \{g\in \Gamma\,|\,\delta({\mathbf a}, g)\ \mbox{is true for $\Gamma$}\}. $$
When $s= 0$ we say that $\delta({\mathbf x}, y)= \delta(y)$ and $D_\delta({\mathbf a})= D_\delta$ are \emph{parameter-free}.  If $D_\delta({\mathbf a})$ is a subgroup of $\Gamma$ then we call it a \emph{definable subgroup} of $\Gamma$.  By a \emph{definable quotient} of $\Gamma$ we mean a quotient of the form $\Gamma/\Lambda$, where $\Lambda$ is a definable normal subgroup of $\Gamma$.

\begin{ex}
\label{ex:B-quotient}
 Let $\beta(x, y)$ be the formula
$$  (\forall z)\ [y, x^z]= 1; $$
then for any group $\Gamma$ and any $a\in \Gamma$ we have $D_\beta(a)= B_\Gamma(a)\unlhd \Gamma$.  Hence $B_\Gamma(a)$ is a definable normal subgroup of $\Gamma$ and $\Gamma/B_\Gamma(a)$ is a definable quotient of $\Gamma$.
\end{ex}

Let $\Gamma= \Gamma^{(0)}, \Gamma^{(1)}, \Gamma^{(2)}, \Gamma^{(3)}$ be a $B$-sequence.  There are four possibilities for $\Gamma^{(3)}$ up to isomorphism.

\begin{enumerate}
 \item $\Gamma^{(3)}= \Gamma$.
 \item $\Gamma^{(3)}= \Gamma^{(1)}= \Gamma/B_\Gamma(g)$ for some $g\in \Gamma$.
 \item $\Gamma^{(3)}= \Gamma^{(1)}/B_{\Gamma^{(1)}}(g_1)$ and $\Gamma^{(1)}= \Gamma/B_\Gamma(g)$ for some $g\in \Gamma$ and some $g_1\in \Gamma^{(1)}$.
 \item $\Gamma^{(3)}= \Gamma^{(2)}/B_{\Gamma^{(2)}}(g_2)$, $\Gamma^{(2)}= \Gamma^{(1)}/B_{\Gamma^{(1)}}(g_1)$ and $\Gamma^{(1)}= \Gamma/B_\Gamma(g)$ for some $g\in \Gamma$, some $g_1\in \Gamma^{(1)}$ and some $g_2\in \Gamma^{(2)}$.
\end{enumerate}

Let $\beta(x,y)$ be as in Example~\ref{ex:B-quotient}.  Define formulas corresponding to each of the four cases above as follows:
\begin{enumerate}
 \item $\beta_1(y)$ is $y= 1$;
 \item $\beta_2(x,y)$ is $\beta(x, y)$;
 \item $\beta_3(x,x',y)$ is $(\forall z)(\forall z')\ [[y, (x')^{z'}], x^z]= 1$;
 \item $\beta_4(x, x', x'', y)$ is $(\forall z)(\forall z')(\forall z'')\ [[[y, (x'')^{z''}], (x')^{z'}],x^z]= 1$.
\end{enumerate}
It is straightforward to check that
\begin{enumerate}
 \item $\Gamma^{(3)}\iso \Gamma/D_{\beta_1}$ in Case (1);
 \item $\Gamma^{(3)}\iso \Gamma/D_{\beta_2}(g)$ in Case (2);
 \item $\Gamma^{(3)}\iso \Gamma/D_{\beta_3}(g, g')$ in Case (3), where $g_1$ is the image of $g'$ in $\Gamma^{(1)}$;
 \item $\Gamma^{(3)}\iso \Gamma/D_{\beta_4}(g, g', g'')$ in Case (4), where $g_1$ (resp., $g_2$) is the image of $g'$ (resp., $g''$) in $\Gamma^{(1)}$ (resp., $\Gamma^{(2)}$).
\end{enumerate}
So in each of the four cases, $\Gamma^{(3)}$ is a definable quotient of $\Gamma$.   To ease notation, we will write $\beta_m({\mathbf x}_m, y)$ for these formulas, where ${\mathbf x}_m$ is the appropriate tuple of variables.  Likewise, we will write $D_{\beta_m}({\mathbf g}_m)$ for the corresponding definable set.  Using this notation, in each case $(m)$ above we have $\Gamma^{(3)}\iso \Gamma/D_{\beta_m}({\mathbf g}_m)$.  
 
Let $\sigma$ be the sentence
$$ (\exists y)\ (y\neq 1)\wedge  ((\forall z)\ [y, y^z]= 1). $$
Then $\sigma$ is true for a group $\Gamma$ if and only if $\Gamma$ has a nontrivial abelian normal subgroup.

For each $m= 1,2,3,4$, let $\sigma^{(m)}({\mathbf x}_m)$ be the formula
$$  (\exists y)\ (\neg\beta_m({\mathbf x}_m, y))\wedge  ((\forall z)\ \beta_m({\mathbf x}_m, [y, y^z]) $$
and let $\psi_{56}^{(m)}({\mathbf x})$ be the formula
$$ (\forall y)\ \neg \beta_m({\mathbf x}_m, y) \implies (\forall w_1,\ldots, w_{56})(\forall z_1,\ldots, z_{56})\ \neg \beta_m\left({\mathbf x}_m, y^{-1}\prod_{i= 1}^{56} [y^{w_i}, y^{z_i}]\right). $$
Let $1\leq m\leq 4$.  It follows from the discussions above that if $\Gamma$ is a group and ${\mathbf g}_m$ is a tuple of the appropriate length from $\Gamma$ then $D_{\beta_m}({\mathbf g}_m)\unlhd \Gamma$ and we have the following:
\begin{equation}
\label{eqn:56_quot}
 \mbox{$\psi_{56}^{(m)}({\mathbf g}_m)$ is true for $\Gamma$ $\iff$ $\psi_{56}$ is true for $\Gamma/D_{\beta_m}({\mathbf g}_m)$.}
\end{equation}
and
\begin{equation}
\label{eqn:sigma_quot}
 \mbox{$\sigma^{(m)}({\mathbf g}_m)$ is true for $\Gamma$ $\iff$ $\sigma$ is true for $\Gamma/D_{\beta_m}({\mathbf g}_m)$}
\end{equation}

Let $\psi_{\rm lin}$ be the sentence
$$ \bigwedge_{m= 1}^4 (\forall {\mathbf x}_m)\ \left(\psi_{56}^{(m)}({\mathbf x}_m)\wedge ((\forall y)\ \beta_m({\mathbf x}_m, y)\vee \sigma^{(m)}({\mathbf x}_m))\right). $$
The next result completes the proof of Theorem~\ref{thm:main}.

\begin{prop}
\label{prop:psi_lin}
 Let $\Gamma$ be a linear group.  Then $\Gamma$ is solvable if and only if $\psi_{\rm lin}$ is true for $\Gamma$.
\end{prop}

\begin{proof}
 Suppose $\Gamma$ is nonsolvable.  By Theorem~\ref{thm:B-sequence} there is a $B$-sequence $\Gamma= \Gamma^{(0)}, \Gamma^{(1)}, \Gamma^{(2)}, \Gamma^{(3)}$ such that  $\Gamma^{(3)}$ is finite and nonsolvable or $\Gamma^{(3)}$ is nontrivial and has no nontrivial abelian normal subgroups.  In the first case, $\psi_{56}$ is false for $\Gamma^{(3)}$ by Theorem~\ref{thm:wilson}, and in the second case, $\sigma$ is false for $\Gamma^{(3)}$.  Now $\Gamma^{(3)}\iso \Gamma/D_{\beta_m}({\mathbf g}_m)$ for some $1\leq m\leq 4$ and some tuple ${\mathbf g}_m$ from $\Gamma$ by the above discussion.  It follows from Equations~\eqref{eqn:56_quot} and \eqref{eqn:sigma_quot} that $\psi_{56}^{(m)}({\mathbf g}_m)$ is false for $\Gamma$ or $\sigma^{(m)}({\mathbf g}_m)$ is false for $\Gamma$.  Moreover, $(\forall y)\ \beta_m({\mathbf g}_m, y)$ is false for $\Gamma$ because $\Gamma^{(3)}\neq 1$.  Hence $\psi_{\rm lin}$ is false for $\Gamma$.
 
 Conversely, suppose $\psi_{\rm lin}$ is false for $\Gamma$.  Then for some $1\leq m\leq 4$ and some tuple ${\mathbf g}_m$ from $\Gamma$, one of the following holds: $\psi_{56}^{(m)}({\mathbf g}_m)$ is false for $\Gamma$, or $(\forall y)\ \beta_m({\mathbf g}_m, y)$ is false for $\Gamma$ and $\sigma^{(m)}({\mathbf g}_m)$ is false for $\Gamma$.  Hence --- by Equations~\eqref{eqn:56_quot} and \eqref{eqn:sigma_quot} ---  we see that $\psi_{56}$ is false for $\Gamma/D_{\beta_m}({\mathbf g}_m)$, or $\Gamma/D_{\beta_m}({\mathbf g}_m)$ is nontrivial and $\sigma$ is false for $\Gamma/D_{\beta_m}({\mathbf g}_m)$.  It follows that $\Gamma/D_{\beta_m}({\mathbf g}_m)$ is nonsolvable (using Example~\ref{ex:no_psi_non_solvable} in the first case and Lemma~\ref{lem:normal_abelian} in the second).  Hence $\Gamma$ is nonsolvable.
\end{proof}

We can trace the success of our strategy back to certain structural features of the solvable radical of linear algebraic groups: the radical of $H^0/R_u(H)$ is the centre of $H^0/R_u(H)$.  This allows us to put $\Gamma^0$ into a connected reductive Zariski envelope by taking a finite series of quotients.  It can happen that $\Gamma$ itself has more complicated structure, but this structure has to be carried by the finite group $\Gamma/\Gamma^0$, and we can detect whether this group is solvable using $\psi_{56}$.

\section{Proof of Theorem~\ref{thm:linear_radical_charsn}}
\label{sec:proof_solvable_radical}

We now give Wilson's formula that characterises the solvable radical of a finite group.

\begin{thm}[{\cite[Thm.\ A]{wilson09}}]
\label{thm:finite_solvable_radical}
 There exists $\kappa\in \NN$ with the following property.  Let $\chi_{\rm finite}(y)$ be the parameter-free formula
 $$ (\forall a_1)\ldots (\forall a_\kappa)(\forall b_1)\ldots (\forall b_\kappa)(\forall c_1)\ldots (\forall c_{56})(\forall d_1)\ldots (\forall d_{56})(\forall h) $$
 $$ \left((h\neq 1) \wedge (h= \prod_{i= 1}^\kappa [y^{a_i}, b_i])\right) \implies \prod_{j= 1}^{56} [h^{c_j}, h^{d_j}]\neq h. $$
 Let $\Gamma$ be any finite group.  Then $R(\Gamma)= \{g\in \Gamma\,|\,\mbox{$\chi_{\rm finite}(g)$ is true}\}$.
\end{thm}

\begin{lem}
\label{lem:not_in_solvable_radical}
 Let $\Gamma$ be any group and let $g\in \Gamma$.  If $\chi_{\rm finite}(g)$ is false then $g\not\in R(\Gamma)$.
\end{lem}

\begin{proof}
 If $\chi_{\rm finite}(g)$ is false then there exists $1\neq h\in D_\Gamma(g)$ such that $h$ can be written as the product of 56 commutators of conjugates of $h$.  It follows from Example~\ref{ex:no_psi_non_solvable} that $D_\Gamma(h)$ is nonsolvable.  Since $D_\Gamma(h)$ is contained in $D_\Gamma(g)$, the latter is not solvable, either.  Hence $g\not\in R(\Gamma)$.
\end{proof}

\begin{prop}
\label{prop:tweaked_B-sequence}
 Let $\Gamma$ be a linear group, let $g\in \Gamma$ and suppose $D_\Gamma(g)$ is nonsolvable.  Then there is a $B$-sequence $\Gamma= \Gamma^{(0)}, \Gamma^{(1)}, \Gamma^{(2)}, \Gamma^{(3)}, \Gamma^{(4)}$ of linear groups such that one of the following holds:
 \begin{itemize}
  \item[(a)] $\Gamma^{(4)}$ is finite and $\chi_{\rm finite}(\pi_4(g))$ is false.
  \item[(b)] $\Gamma^{(4)}$ has no nontrivial abelian normal subgroups and $\pi_4(g)\neq 1$.
 \end{itemize}
 (Here $\pi_4\colon \Gamma\to \Gamma^{(4)}$ is the canonical projection.)
\end{prop}

\begin{proof}
 Below we denote by $\pi_{i,j}$ the canonical projection from $\Gamma^{(i)}$ to $\Gamma^{(j)}$ for $0\leq i< j\leq 4$.  By Proposition~\ref{prop:cores_exist}(a), there exists $g_0\in D_\Gamma(g)$ such that $g_0$ is a core nonsolvable element of $\Gamma$.  Set $\Gamma^{(1)}= \Gamma/B_\Gamma(g_0)$, and let $g'= \pi_{0,1}(g_0)\in \Gamma^{(1)}$.  Then $g'$ is a strong core nonsolvable element of $\Gamma^{(1)}$ (Proposition~\ref{prop:quotient_core}).  By the argument of Proposition~\ref{prop:2-3}, there exists $g_1\in \Gamma^{(1)}$ such that $\Gamma^{(2)}:= \Gamma^{(1)}/B_{\Gamma^{(1)}}(g_1)$ is a nonsolvable linear group admitting a reductive Zariski envelope $H_2$.  We can't now --- as we did in the proof of Proposition~\ref{prop:2-3} --- apply Proposition~\ref{prop:finite-index_abelian} or Proposition~\ref{prop:red} directly to obtain a nonsolvable linear group $\Gamma^{(3)}$ which is finite or has no abelian normal subgroups: for we need to control whether $\pi_{0,3}(g)$ belongs to $R(\Gamma^{(3)})$.  Instead, we proceed as follows.  Let $g'_2= \pi_{1,2}(g')\in \Gamma^{(2)}$.  Then $D_{\Gamma^{(2)}}(g_2')$ is nonsolvable by Lemma~\ref{lem:quot_nonsolv}, so by Proposition~\ref{prop:cores_exist}(a) there exists $g_2\in D_{\Gamma^{(2)}}(g_2')$ such that $g_2$ is a core nonsolvable element of $\Gamma^{(2)}$.  Let $\Gamma^{(3)}= \Gamma^{(2)}/B_{ \Gamma^{(2)}}(g_2)$ and let $g_3= \pi_{2,3}(g_2)\in \Gamma^{(3)}$.  Then $g_3$ is a strong core nonsolvable element of $\Gamma^{(3)}$ by Proposition~\ref{prop:quotient_core}.  Moreover, $H_3:= H_2/C_{H_2}(D_{\Gamma^{(2)}}(g_2))$ is a Zariski envelope for $\Gamma^{(3)}$, and $H_3$ is reductive since $H_2$ is.
 
 We can now apply Proposition~\ref{prop:finite-index_abelian} or Proposition~\ref{prop:red} as in the proof of Proposition~\ref{prop:2-3} to obtain a nonsolvable group $\Gamma^{(4)}= \Gamma^{(3)}/B_{\Gamma^{(3)}}(g_3')$ for some $g_3'\in \Gamma^{(3)}$ such that $\Gamma^{(4)}$ is finite or $\Gamma^{(4)}$ has no nontrivial abelian normal subgroups.  Let $g_4= \pi_{3,4}(g_3)\in \Gamma^{(4)}$.  We claim that $D_{\Gamma^{(4)}}(g_4)\subseteq D_{\Gamma^{(4)}}(\pi_4(g))$.  Since $g_0\in D_\Gamma(g)$ we have $g_2'= \pi_{02}(g_0)\in D_{\Gamma^{(2)}}(\pi_{0,2}(g))$, so $g_2\in D_{\Gamma^{(2)}}(g_2')\subseteq D_{\Gamma^{(2)}}(\pi_{02}(g))$.  Hence $g_4= \pi_{2,4}(g_2)\in D_{\Gamma^{(4)}}(\pi_{2,4}(\pi_{0,2}(g)))= D_{\Gamma^{(4)}}(\pi_4(g))$, and the claim follows.  Since $D_{\Gamma^{(4)}}(g_4)$ is nonsolvable (Lemma~\ref{lem:quot_nonsolv}), we deduce that $D_{\Gamma^{(4)}}(\pi_4(g))$ is nonsolvable.  Thus $\pi_4(g)\not\in R(\Gamma^{(4)})$, so $\pi_4(g)\neq 1$ and if $\Gamma^{(4)}$ is finite then $\chi_{\rm finite}(\pi_4(g))$ is false by Theorem~\ref{thm:finite_solvable_radical}.  This completes the proof.
\end{proof}

\begin{proof}[Proof of Theorem~\ref{thm:linear_radical_charsn}]
 There is a parameter-free formula $\psi'(y)$ such that the following are equivalent for any $g\in \Gamma$:
 \begin{itemize}
  \item[(i)] $\psi'(g)$ is true;
  \item[(ii)] there is a $B$-sequence $\Gamma= \Gamma^{(0)}, \Gamma^{(1)}, \Gamma^{(2)}, \Gamma^{(3)}, \Gamma^{(4)}$ such that (a) $\chi_{\rm finite}(\pi_4(g))$ is false, or (b) $\Gamma^{(4)}$ has no nontrivial abelian normal subgroups and $\pi_4(g)\neq 1$.
 \end{itemize}
  (Here $\pi_4\colon \Gamma\to \Gamma^{(4)}$ is the canonical projection.)  To see this, we can apply arguments similar to those in Section~\ref{sec:main_proof}; the idea is to replace each occurrence of ``$=$'' with ``$=\ {\rm mod}\ \ker(\pi_4)$'' in $\chi_{\rm finite}$ and $\sigma$.
   
 Let $g\in \Gamma$.  We show that $g\in R(\Gamma)$ if and only if $\psi'(g)$ is false.  If $g\not\in R(\Gamma)$  then $D_\Gamma(g)$ is nonsolvable, so $\psi'(g)$ is true by Proposition~\ref{prop:tweaked_B-sequence}.  Conversely, suppose $\psi'(g)$ is true.  Then there is a B-sequence $\Gamma= \Gamma^{(0)}, \Gamma^{(1)}, \Gamma^{(2)}, \Gamma^{(3)}, \Gamma^{(4)}$ such that (a) $\chi_{\rm finite}(\pi_4(g))$ is false, or (b) $\Gamma^{(4)}$ has no nontrivial abelian normal subgroups and $\pi_4(g)\neq 1$.  If (a) holds then $\pi_4(g)\not\in R(\Gamma^{(4)})$ by Lemma~\ref{lem:not_in_solvable_radical}.  If (b) holds then $R(\Gamma^{(4)})= 1$ by Lemma~\ref{lem:normal_abelian}, so $\pi_4(g)\not\in R(\Gamma^{(4)})$.  It follows in both cases that $g\not\in R(\Gamma)$.  Hence we can take $\chi_{\rm lin}(y)$ to be $\neg \psi'(y)$.
\end{proof}

\section{Proof of Theorem~\ref{thm:solvability_LAG}}
\label{sec:proof_LAG}

We now prove Theorem~\ref{thm:solvability_LAG}.  First we recall some constructions from \cite{martin}.  Given a linear algebraic group $G$ over a field $k$, we can regard $G$ as the subgroup of $\SL_n(k)$ defined by certain polynomials in the matrix entries.  We can then translate a sentence in the language of groups into a sentence in the language of rings.

Let $n,r\in \NN$.  We say that a closed (i.e., Zariski-closed) subgroup $G$ of $\SL_n(k)$ \emph{has complexity at most $r$} if $G$ is the set of zeroes of some polynomials $f(X_{ij})$ in the matrix entries $X_{ij}$ such that each polynomial has total degree at most $r$.

\begin{prop}
\label{prop:group_to_ring}
 Let $\psi$ be an ${\mathcal L}_{\rm gp}$-sentence, and let $n,r\in \NN$.  Then there is an ${\mathcal L}_{\rm ring}$-sentence $\psi_{n,r}$ such that for every field $k$, the following are equivalent:
 \begin{itemize}
  \item[(a)] For every closed subgroup $G$ of $\SL_n(k)$ of complexity at most $r$, $\psi$ is true for $G$.
  \item[(b)] $\psi_{n,r}$ is true for $k$.
 \end{itemize}
\end{prop}

\begin{proof}
 This follows from the discussion in \cite[Sec.\ 2]{martin}; the argument there is presented for some specific sentences $\psi$, but it works for any $\psi$.  Roughly speaking, the idea is (a) to quantify over all closed subgroups $G$ of $\SL_n(k)$, and (b) to replace each variable $g$ representing an element of $G$ with variables $X_{ij}$ for $1\leq i,j\leq n$, adding conditions to ensure that the $X_{ij}$ represent matrix entries of an element of $G$.  For a fixed closed subgroup $G$ of $\SL_n(k)$ we need parameters from our field $k$ to write down the polynomials that define $G$, but we can eliminate this dependence by quantifying over all such polynomials.  Since we are assuming $G$ has complexity at most $r$, there are only finitely many parameters to consider, so this condition is captured by a sentence of the form
 $$ (\forall x_1)\cdots (\forall x_s)\,\gamma_{n,r}(x_1,\ldots, x_s). $$
 The sentence $\psi_{n,r}$ has the form
 $$ ((\forall x_1)\cdots (\forall x_s)\,\gamma_{n,r}(x_1,\ldots, x_s))\implies \widehat{\psi}, $$
 where $\widehat{\psi}$ is obtained from $\psi$ by replacing each variable $g\in G$ with variables $X_{ij}\in k$, as described above.  For more details, see \emph{loc.\ cit.}
\end{proof}

\begin{cor}
\label{cor:finite_fields_enough}
 Let $\psi$, $n,r$ and $\psi_{n,r}$ be as in Proposition~\ref{prop:group_to_ring}.  Suppose that:
 
 (a) $\psi$ is universal, or
 
 (b) $\psi$ has the form $\mu\implies \nu$, where $\mu$ and $\nu$ are universal sentences.
 
 Suppose also that $\psi_{n,r}$ is true for every finite field.  Then $\psi_{n,r}$ is true for every algebraically closed field.
\end{cor}

\begin{proof}
 We give the proof for case (b); case (a) is similar.  Write $\psi_{n,r}$ in the form
 $$  ((\forall x_1)\cdots (\forall x_s)\,\gamma_{n,r}(x_1,\ldots, x_s))\implies \widehat{\psi}  $$
 as in Proposition~\ref{prop:group_to_ring}.  It follows from the construction described there that $\widehat{\psi}$ has the form $\widehat{\mu}\implies \widehat{\nu}$, where $\widehat{\mu}$ and $\widehat{\nu}$ are universal.  So we can write $\widehat{\mu}$ in the form
 $$ (\forall y_1)\cdots (\forall y_t)\,\delta(y_1,\ldots, y_t) $$
 and 
 $\widehat{\nu}$ in the form
 $$ (\forall z_1)\cdots (\forall z_u)\,\epsilon(z_1,\ldots, z_u). $$
 
By the Lefschetz Principle \cite[Thm.\ 2.1]{martin}, it is enough to show that $\psi_{n,r}$ is true for $\ovl{\FF_p}$ for every prime $p$.  So let $p$ be a prime and let $a_1,\ldots, a_s, b_1,\ldots, b_t\in \ovl{\FF_p}$.  Suppose $\gamma_{n,r}(a_1,\ldots, a_s)$ and $\delta(b_1,\ldots, b_t)$ are true for $\ovl{\FF_p}$.  Let $c_1,\ldots, c_u\in \ovl{\FF_p}$; it is enough to show that $\epsilon(c_1,\ldots, c_u)$ is true for $\ovl{\FF_p}$.

There is a power $q$ of $p$ such that $a_1,\ldots, a_s, b_1,\ldots, b_t, c_1,\ldots, c_u$ belong to $\FF_q$.  Now $\gamma_{n,r}(a_1,\ldots, a_s)$ and $\delta(b_1,\ldots, b_t)$ are true for $\FF_q$, as they are true for $\ovl{\FF_p}$.  Since $\psi_{n,r}$ is true for $\FF_q$, it now follows that $\epsilon(c_1,\ldots, c_u)$ is true for $\FF_q$.  Hence $\epsilon(c_1,\ldots, c_u)$ is true for $\ovl{\FF_p}$ as well.  This shows that $\psi_{n,r}$ is true for $\ovl{\FF_p}$, as required.
\end{proof}

\begin{proof}[Proof of Theorem~\ref{thm:solvability_LAG}]
 If $\Gamma$ is a group and $\psi_{56}$ is false for $\Gamma$ then $\Gamma$ is nonsolvable (Example~\ref{ex:no_psi_non_solvable}).  It suffices to show, therefore, that if $\Gamma$ is a linear algebraic group over an algebraically closed field $k$ and $\psi_{56}$ is true for $\Gamma$ then $\Gamma$ is solvable.  So fix $n\in \NN$.  We know from Lemma~\ref{lem:derived_length} that if $k$ is a field and $\Gamma$ is a solvable subgroup of $\SL_n(k)$ then ${\rm Der}(\Gamma)\leq f(n)$.  
 
 Let $\phi= \lambda_{f(n)}$, where the sentences $\lambda_m$ are as in Section~\ref{sec:prelim}.  We claim that if $G$ is a closed subgroup of $\SL_n(k)$ over an algebraically closed field $k$ of complexity at most $r$ then $\psi_{56} \implies \phi$ is true for $G$.  By Proposition~\ref{prop:group_to_ring} it is enough to prove that $(\psi_{56} \implies \phi)_{n,r}$ is true for every algebraically closed field $k$ and every $r\in \NN$.  The sentences $\psi_{56}$ and $\phi$ are universal, so by Corollary~\ref{cor:finite_fields_enough} it suffices to show that $(\psi_{56} \implies \phi)_{n,r}$ is true for every finite field and every $r\in \NN$.  So let $r\in \NN$ and let $k'$ be a finite field.  Let $G$ be a closed subgroup of $\SL_n(k')$ of complexity at most $r$; it is enough by Proposition~\ref{prop:group_to_ring} to show that $\psi_{56}\implies \phi$ is true for $G$.  Suppose $\psi_{56}$ is true for $G$.  Since $G$ is finite, $G$ is solvable by Theorem~\ref{thm:wilson}. Lemma~\ref{lem:derived_length} implies that ${\rm Der}(G)\leq f(n)$, so $\phi$ is true for $G$.  Hence $\psi_{56} \implies \phi$ is true for $G$, as required.  It follows that if $\psi_{56}$ is true for $G$ then ${\rm Der}(G)\leq f(n)$; in particular, $G$ is solvable.  This completes the proof.
 \end{proof}
 
\begin{rem}
 We do not know whether $\psi_{56}$ axiomatises solvability for the class of linear algebraic groups over an arbitrary field.  We can show, however, that if $\Gamma$ is the group of $k$-points of a nontrivial split semisimple algebraic group over a field $k$ such that $|k|> 3$ then $\psi_{56}$ is false for $\Gamma$.  For $\Gamma$ contains a copy of $\SL_2(k)$ or $\PSL_2(k)$, and $\psi_{56}$ is false for both these groups by Example~\ref{ex:SL2}, so $\psi_{56}$ is false for $\Gamma$.
\end{rem}

\section{Axiomatisability by universal sentences}
\label{sec:universal}

A subgroup of a solvable group is solvable, so it is reasonable to ask the following question.  Is there a universal sentence that axiomatises solvability for linear groups?  The answer is yes if we replace linear groups with finite groups, because $\psi_{56}$ is universal.  But $\psi_{56}$ will not do for linear groups (see Example~\ref{ex:no_psi_non_solvable}).  The next example, which proves Theorem~\ref{thm:no_universal}, shows that the answer to the question is no, even if we restrict to finitely generated linear groups.

\begin{ex}
\label{ex:cong}
 Let $\Gamma= \SL_2(\ZZ)$ and let $p$ be either 2 or 3.  For each $n\in \NN$, the ring homomorphism $\ZZ\to \ZZ/p^n \ZZ$ gives rise to a homomorphism $\phi_n\colon \SL_2(\ZZ)\to \SL_2(\ZZ/p^n\ZZ)$ given by reducing matrix entries mod $p^n \ZZ$.  Let $\Lambda= {\rm ker}(\phi_1)$ (the first $p$-congruence kernel of $\SL_2(\ZZ)$) and let $\Gamma_n= \phi_n(\SL_2(\ZZ))$ for each $n\in \NN$.  Each $\Gamma_n$ is solvable, since it is an extension of the finite $p$-group $\phi_n(\Lambda)$ by the solvable group $\SL_2(\FF_p)$. The $\phi_n$ give rise to an embedding $\phi\colon \SL_2(\ZZ)\to \prod_{n= 1}^\infty \Gamma_n$.  
 
 Choose an ultrafilter ${\mathcal U}$ on $\NN$.  Define $\alpha\colon \Gamma\to \prod_{\mathcal U} \Gamma_n$ by $\alpha= \pi\circ \phi$, where $\pi\colon \prod_{n= 1}^\infty \Gamma_n\to \prod_{\mathcal U} \Gamma_n$ is the canonical projection.  We claim that $\alpha$ is injective.  So let $g\in {\rm ker}(\alpha)$.  Then the set $\{n\in \NN\,|\,\phi_n(g)= 1\}$ belongs to ${\mathcal U}$, so it is infinite.  But the subgroups ${\rm ker}(\phi_n)$ form a decreasing chain, so we must have $\phi_n(g)= 1$ for all $n\in \NN$.  Hence $g= 1$.
 
 Suppose $\psi$ is a universal sentence that axiomatises solvability for the class of finitely generated linear groups.  Then $\psi$ is true for every $\Gamma_n$, so $\psi$ is true for $\prod_{\mathcal U} \Gamma_n$ by \L o\'s's Theorem.  Now $\Gamma$ is isomorphic to a subgroup of $\prod_{\mathcal U} \Gamma_n$, so $\psi$ is true for $\Gamma$.  But $\Gamma$ is finitely generated and virtually free, so $\Gamma$ is nonsolvable.  This gives a contradiction.
\end{ex}

\section{Profinite groups}
\label{sec:profinite}

Theorem~\ref{thm:not_res_finite} shows that the analogue of Theorem~\ref{thm:main} fails for the class of topologically finitely generated profinite groups.  The following example forms an ingredient in the proof of Theorem~\ref{thm:not_res_finite}, and shows that the analogue of Theorem~\ref{thm:B-sequence} also fails.

\begin{ex}
\label{ex:B-failure}
 Let $p_1, p_2, \ldots$ be a sequence of distinct primes.  For each $n\in \NN$, choose a 2-generator finite $p_n$-group $\Gamma_n$ such that ${\rm Der}(\Gamma_n)\geq n$ and choose generators $a_n, b_n$ for $\Gamma_n$.  Let $\Gamma= \prod_{n= 1}^\infty \Gamma_n$.  If $g\in \Gamma$ then $B_\Gamma(g)$ is a closed subgroup of $\Gamma$, so $\Gamma/B_\Gamma(g)$ is also a profinite group.  Repeating this argument, we see that if $\Gamma= \Gamma^{(0)}, \Gamma^{(1)},\ldots, \Gamma^{(m)}$ is a $B$-sequence of length $m$ then $\Gamma^{(m)}$ has the form $\Gamma/\Lambda$ for some closed normal subgroup $\Lambda$ of $\Gamma$.  We show that any nontrivial group of the form $\Gamma/\Lambda$ as above is topologically finitely generated, has nontrivial centre and is solvable if it is finite.
 
 So let $\Lambda$ be any closed normal subgroup of $\Gamma$.  Let $\pi_n\colon \Gamma\to \Gamma_n$ be the canonical projection, and let $\Lambda_n= \pi_n(\Lambda)$.  Since the orders of the $\Gamma_n'$ are powers of distinct primes, we have $(\pi_1\times\cdots \times \pi_N)(\Lambda)= \Lambda_1\times\cdots \times \Lambda_N$ for any $N\in \NN$.  It follows that $\Lambda= \prod_{n= 1}^\infty \Lambda_n$.  In particular, if we set $a= (a_n)_{n= 1}^\infty$ and $b= (b_n)_{n= 1}^\infty$ then the closed normal subgroup of $\Gamma$ generated by $a$ and $b$ is $\Gamma$, so $\Gamma$ is topologically finitely generated.  We deduce also that $\Gamma/\Lambda\cong \prod_{n= 1}^\infty \Gamma_n/\Lambda_n$.  If $\Lambda\neq \Gamma$ then $\Gamma_n/\Lambda_n$ is a nontrivial $p_n$-group for some $n\in \NN$, so $Z(\Gamma_n/\Lambda_n)\neq 1$; hence $Z(\Gamma/\Lambda)$ is nontrivial.  Finally, if $[\Gamma\colon \Lambda]< \infty$ then there exists $N\in \NN$ such that $\Lambda_n= \Gamma_n$ for all $n\geq N$, so $\Gamma/\Lambda\cong \prod_{n= 1}^{N- 1} \Gamma_n/\Lambda_n$ is solvable.
\end{ex}

\begin{rem}
 Note that an ultraproduct of profinite groups need not be profinite, or even residually finite, so we cannot prove that finite axiomatisability for solvability fails for profinite groups using the ultraproduct argument from Section~\ref{sec:prelim}.  For example, let $\Gamma_1, \Gamma_2, \ldots$ and $\Gamma$ be as in Example~\ref{ex:B-failure} and let ${\mathcal U}$ be an ultrafilter on $\NN$.  Let $\pi\colon \Gamma\to \prod_{\mathcal U} \Gamma_n$ be the canonical projection.  If $\Gamma'$ is a finite-index subgroup of $\prod_{\mathcal U} \Gamma_n$ then $\pi^{-1}(\Gamma')$ is a finite-index subgroup of $\Gamma$, so $\pi^{-1}(\Gamma')$ is open by \cite[Thm.\ 1.1]{NS} since $\Gamma$ is topologically finitely generated.  Hence $\pi^{-1}(\Gamma')$ contains $\prod_{n= N}^\infty \Gamma_n$ for some $N\in \NN$.  It follows that $\Gamma'= \pi(\pi^{-1}(\Gamma'))= \prod_{\mathcal U} \Gamma_n$.  So $\prod_{\mathcal U} \Gamma_n$ contains no proper finite-index subgroups at all.
\end{rem}

\appendix

\section{The contribution of generative AI}
\label{app:AI}

In this appendix we discuss the contribution of generative artificial intelligence (GenAI) to the paper.  We used GPT--5.6 Sol Ultra and ChatGPT 5.6 Sol Pro in the proof of Theorem~\ref{thm:main}.  In our initial prompt we asked whether solvability is finitely axiomatisable for the class of linear groups, then followed this with further prompts to refine the argument and carry out adversarial checks.  The GenAI agent produced a proof of Theorem~\ref{thm:main} in the form of a LaTeX document.  The total computation time required was around 13 hours.  We did not check the agent's proof in detail: instead we wrote our own proof based on the ideas provided by the agent, simplifying and improving the argument.  For instance, the agent gave an upper bound of 4 for the length of the $B$-sequence in Theorem~\ref{thm:B-sequence}, and we have reduced this to 3.  Our main contribution was to the argument for reducing to the case when $\Gamma$ has a reductive Zariski envelope.

The main ingredients in the proof of Theorem~\ref{thm:main} are the notion of a $B$-sequence and the boundedness result in Theorem~\ref{thm:B-sequence}.  Theorem~\ref{thm:B-sequence} appeared without specific prompting as a byproduct of the GenAI agent's argument; to the best of our knowledge it is new.  The GenAI agent did not cite any sources for these ideas, and we have not been able to find anything relevant in the literature.  (Note that the notation $B_\Gamma(g)$ comes from the GenAI agent but the terminology ``$B$-sequence'' is our own.)

A different version of ChatGPT gave us some preliminary (but incomplete) arguments relevant to Theorem~\ref{thm:not_res_finite}.  We ran a final check on the paper using a free version of Claude; it found various typos and a mistake in the proof of Theorem 1.7.  We did not use generative AI to obtain any of the other results in this paper.  The authors have checked the entire paper carefully and take full responsibility for the correctness of the results therein.


\bigskip
\bigskip
\noindent {\bf Acknowledgements:} The first author was supported by a London Mathematical Society Undergraduate Research Bursary.  The second author is grateful to the Isaac Newton Institute for Mathematical Sciences, Cambridge, for support and hospitality during the programme ``Algebraic groups, geometry, invariants and related topics'', where some of the work on this paper was undertaken, and to participants of the programme for helpful discussions on the use of generative AI in mathematics; the programme was supported by EPSRC grant EP/Z000580/1.  He is also grateful to Hendrik Lenstra and Samuel Tiersma for introducing him to Theorem~\ref{thm:wilson} and for suggesting applying the methods of \cite{martin} to the study of solvability for linear algebraic groups.  For the purpose of open access, the authors have applied a Creative Commons Attribution (CC BY) licence to any Author Accepted Manuscript version arising from this submission.

\end{document}